\documentclass[11pt]{article}
\usepackage[margin=1in]{geometry}
\usepackage{amsmath,amssymb,amsthm,mathtools}
\usepackage[T1]{fontenc}
\usepackage{microtype}
\usepackage{graphicx}
\usepackage{array,longtable}
\usepackage{float}
\usepackage[hidelinks]{hyperref}
\newtheorem{theorem}{Theorem}[section]
\newtheorem{proposition}[theorem]{Proposition}
\newtheorem{lemma}[theorem]{Lemma}
\newtheorem{definition}[theorem]{Definition}
\newtheorem{corollary}[theorem]{Corollary}

\newtheorem{remark}[theorem]{Remark}
\newtheorem{example}[theorem]{Example}
\newtheorem{problem}[theorem]{Problem}

\newcommand{\outL}{\ensuremath{\mathrm{L}}}\newcommand{\outR}{\ensuremath{\mathrm{R}}}
\newcommand{\outP}{\ensuremath{\mathrm{P}}}\newcommand{\outN}{\ensuremath{\mathrm{N}}}
\newcommand{\DFA}{\ensuremath{\mathrm{DFA}}}\newcommand{\val}{\mathrm{val}}
\newcommand{\Z}{\mathbb{Z}}\newcommand{\N}{\mathbb{N}}
\newcommand{\st}{\ast}  
\newcommand{\up}{\mathord{\uparrow}}\newcommand{\down}{\mathord{\downarrow}}
\newcommand{\code}[1]{\texttt{#1}}

\title{The Budgetary Hierarchy of Partizan Octal Games}

\author{Kai Liang}

\date{}

\begin{document}
\maketitle

\begin{abstract}
We study the outcomes of two-digit partizan octal games under normal play. Finite automata decide
the outcomes of many such games, but some cannot be decided in this way. We introduce a budget:
an integer weight attached to each heap size, whose total sign determines the winner. The set of
heap sizes on which a budget is defined is called its budget support. According to the size of
the support, we distinguish complete budgetary games (budget defined on all heap sizes), almost
budgetary games (budget defined on a cofinite set), and partial budgetary games (budget defined
on a two-element set). These three classes are inclusive.

We prove that whenever a game has a budget with one positive and one negative value on a
two-element set, its outcome cannot be decided by a finite automaton; hence the outcomes of games
in all three classes cannot be decided by a finite automaton. Among the \(2556\) nontrivial
two-digit games, we find \(68\) complete budgetary games, \(22\) properly almost budgetary games,
and \(167\) properly partial budgetary games, and we completely characterize the outcomes of the
first two classes. We also prove a structure theorem for budget supports, discuss the analogous
theory under mis\`ere play, and list open problems. These counts come from finite computations;
the exhaustiveness of the classification remains open.
\end{abstract}

\section{Introduction}\label{sec:intro}

Octal games were introduced by Guy and Smith \cite{Octal1956}, and their partizan version by
Fraenkel and Kotzig \cite{PartOctal1987}. We study two-digit partizan octal games, whose rules
are encoded by pairs of octal strings. A finite-automaton method \cite{LiangFA} decides the
outcomes of a substantial class of these games, but not every game's outcome can be decided by
a deterministic finite automaton \((\DFA)\).

The simplest counterexample is \(\code{0.1:0.01}\): Left can remove only a whole heap of size
\(1\), and Right only a whole heap of size \(2\). The number of moves available to each player
equals the number of heaps of the corresponding size; the player with more moves wins, and if
the counts are equal the second player wins. Thus deciding the outcome amounts to comparing two
counts. The rules are simple, but this involves unbounded counting and cannot be performed by a
finite automaton.

Our central notion is a \emph{budget}: assign an integer weight \(f(h)\) to each heap size \(h\).
Intuitively, \(f(h)\) measures Left's net advantage over Right on this heap. If the total weight
is nonzero, its sign determines the winner; in complete budgetary games, total weight zero also
corresponds to a second-player win. For example, \(\code{0.1:0.01}\) has budget
\[
  f(h)=
  \begin{cases}
    1, & h=1; \\
    -1, & h=2; \\
    0, & h>2.
  \end{cases}
\]

We focus on budgets taking both positive and negative values (called \emph{mixed budgets});
otherwise the game degenerates to a simple type whose outcome can be decided by a finite
automaton. For a mixed budget, the set \(S\) of heap sizes on which it is defined is called its
\emph{budget support}. If a mixed budget can be defined on all heap sizes, call the game
\emph{complete budgetary}; if it can be defined on a cofinite set, call it \emph{almost
budgetary}; if it suffices that it can be defined on a two-element set (with one positive and one
negative value), call it \emph{partial budgetary}. The three conditions weaken successively, so
the three classes are nested:
\[
  \text{complete budgetary}\ \subseteq\ \text{almost budgetary}\ \subseteq\
  \text{partial budgetary}.
\]
They form the \emph{budget hierarchy} studied in this paper.

For ease of terminology, we call a game \emph{properly almost budgetary} if it is almost
budgetary but not complete budgetary, and \emph{properly partial budgetary} if it is partial
budgetary but not almost budgetary.

We classify the \(2556\) nontrivial two-digit partizan octal games, finding \(68\) complete
budgetary games, \(22\) properly almost budgetary games, and \(167\) properly partial budgetary
games. We prove that every game with a pair budget has no outcome \(\DFA\), so all three classes
have no outcome \(\DFA\). We also completely characterize the outcomes of the \(68\) complete
budgetary games and the \(22\) properly almost budgetary games, and prove a structure theorem for
budget supports: all single-heap values in a mixed budget support are integer multiples of one
positive short game, with coefficients of both signs. Furthermore, we apply the same hierarchy to
mis\`ere play and prove the sign-flip relation for the dual recurrence.

Section~\ref{sec:prelim} introduces the notation and definitions, and proves that games with a
pair budget have no outcome \(\DFA\). Sections~\ref{sec:complete}--\ref{sec:partial} treat
complete budgetary, properly almost budgetary, and properly partial budgetary games.
Section~\ref{sec:budget-supports} develops the structure of budget supports, including the
infinite case. Section~\ref{sec:misere} treats mis\`ere play, and Section~\ref{sec:open} lists
open problems.

\section{Preliminaries}\label{sec:prelim}

Throughout, \(\N=\{0,1,2,\dots\}\) and \(\N^+=\{1,2,\dots\}\); heap sizes belong to \(\N^+\).

\subsection{Octal notation and positions}\label{sec:notation}

A \emph{partizan octal code} $X:Y$ consists of two octal strings $X=d_0.d_1d_2\cdots$ and
$Y=e_0.e_1e_2\cdots$. For each $k\ge1$, the digit $d_k\in\{0,\dots,7\}$ (written in binary) tells
Left which splittings are allowed after removing $k$ tokens from one heap:
\[
d_k = b_0 + 2b_1 + 4b_2,
\qquad
\begin{array}{l@{\ }l}
b_0=1 & \text{remove the whole heap (no remainder);}\\
b_1=1 & \text{leave one heap of $h-k$ tokens;}\\
b_2=1 & \text{split the remainder into two nonempty heaps.}
\end{array}
\]
Right's moves are described symmetrically by $e_k$. The digit $d_0$ is the ``$0$-spell'': a move
that removes no token. In a \emph{two-digit} code ``$0.xy$'' the significant digits are $d_1=x$ and
$d_2=y$ (with $d_0=0$); a code ``$4.x$'' has $d_0=4$, i.e.\ a heap may be split into two nonempty
heaps of sizes $h_1,h_2$ with $h_1+h_2=h$ without removing any token, together with $d_1=x$.

Throughout, we study partizan octal games whose Left and Right codes are both \emph{two-digit}:
of the form ``$0.xy$'' (the two digits being $d_1,d_2$) or ``$4.x$'' (the two digits being
$d_0,d_1$).

\begin{example}
$\code{0.14:0.12}$: Left either removes a heap of size $1$ ($d_1=1$) or \emph{splits} a heap after
removing $2$ ($d_2=4$: $h\mapsto (h_1)+(h_2)=(h_1,h_2)$ with $h_1+h_2=h-2$); Right either removes size $1$ or
\emph{reduces} after removing $2$ ($d_2=2$: $h\mapsto (h-2)$).
\end{example}

A \emph{position} is a multiset $M$ of heap sizes. We write the position with heaps
$h_1,\dots,h_k$ as $(h_1,\dots,h_k)$; in particular a single heap is $(h)$. Addition of
positions is concatenation, so $(h_1)+(h_2)=(h_1,h_2)$, and we write $n\cdot(h)$ for $n$ copies
of a heap of size $h$.

\subsection{Outcomes and game values}\label{sec:outcomes}

Under normal play a player unable to move loses. Write $o_L(M)$ (resp.\ $o_R(M)$) for the winner
of the position in which Left (resp.\ Right) moves first; each of $o_L(M),o_R(M)$ is $\outL$ or
$\outR$. The \emph{outcome} $o(M)$ of the (unlabelled) multiset $M$ records this pair as one of
four symbols:
\[
o(M)=\begin{cases}
\outL, & o_L(M)=o_R(M)=\outL,\\
\outR, & o_L(M)=o_R(M)=\outR,\\
\outN, & o_L(M)=\outL,\ o_R(M)=\outR,\\
\outP, & o_L(M)=\outR,\ o_R(M)=\outL,
\end{cases}
\]
namely Left wins ($\outL$), Right wins ($\outR$), first player wins ($\outN$), or second player
wins ($\outP$).

We shall also use the standard combinatorial game value of a single heap $h$: the short game
\[
G(h)=\{G(h^L_1)+\cdots+G(h^L_k) \mid G(h^R_1)+\cdots+G(h^R_\ell)\},
\]
where $h^L_i$ and $h^R_j$ range over Left's and Right's moves on $h$.\footnote{All game values
(canonical forms), game comparisons, and zero-game cancellations in this paper are computed with
the \texttt{pycgt} package, a pure-Python combinatorial game theory library
(\texttt{https://pypi.org/project/pycgt/}).} We recall the named values
\[
\st=\{0\mid0\},\qquad \up=\{0\mid\st\},\qquad \down=\{\st\mid0\},
\]
the star, the \emph{up}, and the \emph{down} infinitesimal, satisfying $\up+\down=0$. A game that
is \emph{not} a number is \emph{hot} (a \emph{switch} $\{x\mid y\}$ with $x>y$ in the strict
game-theoretic sense) or \emph{fuzzy} (such as $\st$); a game with value $0$ is \emph{infinitesimal}
if it is neither positive nor negative.

\subsection{Supports, budget levels, and sign tests}\label{sec:budget}

Let \(S\subseteq\N^+\) be nonempty and let \(f:S\to\Z\). For a finite multiset \(M\) supported on
\(S\), write \(\val(M)=\sum_{h\in M}f(h)\). We call \(f\) a \emph{budget on \(S\)} if
\[
\val(M)>0\Rightarrow o(M)=\outL,\qquad
\val(M)<0\Rightarrow o(M)=\outR,\qquad
\val(M)=0\Rightarrow o(M)=\outP.
\]
It is \emph{mixed} if it takes both positive and negative values. The domain \(S\) is its
\emph{support set}; where zero weights matter, we also define the \emph{effective support}
\(\operatorname{Supp}(f)=\{h:f(h)\ne0\}\).

\begin{definition}[Complete budgetary, almost budgetary, and partial budgetary games]\label{def:levels}
A game is
\begin{itemize}
\item \emph{complete budgetary} if \(\N^+\) carries a mixed budget (equivalently, if it is
sign-separable on all heap sizes);
\item \emph{almost budgetary} if some cofinite \(S\subseteq\N^+\) carries a mixed budget;
\item \emph{partial budgetary} if some two-element \(S=\{a,b\}\) carries a mixed budget. We
also call such a budget a \emph{pair budget}.
\end{itemize}
\end{definition}

The three properties are inclusive: restricting a mixed budget on \(\N^+\) to a cofinite subset
(with both sign witnesses) gives a budget on a cofinite set, and restricting it to a pair with
opposite signs gives a budget on a pair. Hence
\[
  \text{complete budgetary}\ \subseteq\ \text{almost budgetary}\ \subseteq\ \text{partial budgetary}.
\]
\begin{lemma}[One-sided simplicity]\label{lem:one-sided}
(i) If a finite game \(G\) has no Right options, then its value is a nonnegative integer. It is
the least \(x\in\N\) such that no Left option \(L\) of \(G\) satisfies \(L\ge x\).

(ii) Dually, if \(G\) has no Left options, its value is a nonpositive integer, namely the greatest
\(x\in\mathbb Z_{\le0}\) such that no Right option \(R\) satisfies \(R\le x\).
\end{lemma}

\begin{proof}
We use the comparison criterion and the elementary fact that no left option of a game can be
\(\ge\) that game: if \(L\) is a left option of \(G\), then \(G\le L\) fails because a left
option of \(G\) (namely \(L\)) is \(\ge L\), so \(L\not\ge G\).

For (i), let \(x\) be as in the statement. As a number, the nonnegative integer \(x\) has no
Right options. Since no Left option is \(\ge x\), comparison gives \(G\le x\). If \(x=0\), the
absence of Right options of \(G\) and of Left options of \(0\) gives \(0\le G\). If \(x>0\),
minimality gives a Left option \(L\ge x-1\). If \(x-1\ge G\), then \(L\ge x-1\ge G\), contradicting
that no Left option is \(\ge G\). Hence \(x-1\not\ge G\), and comparison gives \(x\le G\). Thus
\(G=x\). Part (ii) follows by duality.
\end{proof}

\subsection{Budget recurrence}\label{sec:recurrence}

We now introduce a class of budgets generated by a recurrence over heap sizes.

\begin{definition}[Budget recurrence]\label{def:recurrence}
For each heap size \(a\) define the Left and Right option bounds
\[
L(a)=\max_{a\to(h_1,\dots,h_k)\text{ by Left}}\Bigl[1+\sum_i f(h_i)\Bigr],
\qquad
R(a)=\min_{a\to(h_1,\dots,h_k)\text{ by Right}}\Bigl[-1+\sum_i f(h_i)\Bigr],
\]
with \(L(a)=-\infty\) if Left has no move on \(a\) and \(R(a)=+\infty\) if Right has none. Then
\(f(a)\) is the \emph{simplest integer} in the interval \([L(a),R(a)]\):
\[
f(a)=\begin{cases}
0, & L(a)\le0\le R(a),\\
L(a), & L(a)>0,\\
R(a), & R(a)<0.
\end{cases}
\]
If \(L(a)>R(a)\), the interval is empty and \(f(a)\) is \emph{undefined}.
\end{definition}

The ``simplest integer'' is the integer of smallest absolute value in the interval (ties broken
toward \(0\)); it is the integer analogue of Conway's simplicity rule. Section~\ref{sec:complete}
proves that whenever this recurrence is defined on all heaps and its \(f\) is mixed, \(f\) is a
budget on all heap sizes. The converse fails: \(\code{0.2:0.11}\) has a full mixed budget, as the
proof in Section~\ref{sec:complete} shows, although the recurrence is undefined at heap
\(2\).

\begin{definition}[Switch heap]\label{def:switch}
A heap size \(a\) is a \emph{switch} (or \emph{recurrence switch}) if \(L(a)>R(a)\), i.e.\ if the
simplest-integer recurrence fails at \(a\). The \emph{switch set} is the set of all switch heap
sizes.
\end{definition}

\subsection{A general no-DFA obstruction}\label{sec:nodfa-general}

\begin{proposition}[No outcome \DFA{} for partial budgetary games]\label{prop:partial-nodfa}
Every partial budgetary game has no outcome \DFA. In particular, the same holds for every
complete budgetary game and every almost budgetary game.
\end{proposition}

\begin{proof}
Let \(G\) be a partial budgetary game. By Definition~\ref{def:levels}, there is a two-element
support \(\{a,b\}\) with a mixed budget \(f\). Relabeling if necessary, assume \(a>b>0\) and write
\(f(a)=p>0\), \(f(b)=-q<0\) (the opposite sign is symmetric). Let \(p',q'>0\) be coprime with
\(p=p'g\), \(q=q'g\). A position using only heaps of sizes
\(a,b\), with \(m\) copies of \(a\) and \(n\) copies of \(b\), is \(\outP\) exactly when
\(mp=nq\), i.e. \(m=q't\) and \(n=p't\) for some \(t\ge0\). Encode a heap of size \(a\) by
\(x\) and one of size \(b\) by \(y\); the \(\outP\)-language restricted to these two heap sizes is
\(\{x^{q't}y^{p't}:t\ge0\}\), which is not regular. If an outcome \DFA{} existed, intersecting its
\(\outP\)-language with \(x^*y^*\) would give a regular language, a contradiction.
\end{proof}

\begin{example}\label{ex:nodfa}
$\code{0.1:0.01}$ has $f(1)=1$, $f(2)=-1$, and $f(h)=0$ for $h\ge3$; thus $\val(M)$ is the
number of size-$1$ heaps minus the number of size-$2$ heaps. The $\outP$-positions are exactly
those with equal numbers of the two heap sizes. Comparing two unbounded counts cannot be done by
a finite automaton, so this language is not regular.
\end{example}

\section{Complete budgetary games}\label{sec:complete}

\subsection{Canonical budgets and the complete budgetary class}

By Definition~\ref{def:levels}, a game is complete budgetary precisely when it has a mixed budget on all
heap sizes. The following lemma gives a sufficient condition for such a budget to exist.

\begin{lemma}[Canonical budget]\label{lem:canonical}
If the recurrence of Definition~\ref{def:recurrence} is defined on every heap \(a\) and its
result \(f\) is mixed, then \(f\) is a mixed budget on \(\N^+\). In particular, the game is complete budgetary.
\end{lemma}

\begin{proof}
By the simplest-integer rule $L(a)\le f(a)\le R(a)$ for every $a$; combining with
the definition of $L,R$ gives the invariant: a Left move $a\to(h_1,\dots,h_k)$ satisfies
$\sum_i f(h_i)\le f(a)-1$, and a Right move satisfies $\sum_i f(h_i)\ge f(a)+1$. Thus a Left move
decreases $\val$ by at least $1$, a Right move increases it by at least $1$.

We prove by induction on \(s=\sum_{h\in M}h\) that
\[
o_L(M)=\outL\iff\val(M)>0,\qquad o_R(M)=\outR\iff\val(M)<0 .
\]
The base \(s=0\) is the empty position (\(\val=0\), \(o_L=\outR\), \(o_R=\outL\)). For \(s>0\): if
\(\val(M)>0\) then some heap \(a\in M\) has \(f(a)>0\), whence \(f(a)=L(a)\) (simplest-integer
rule), and Left's best move on \(a\) reaches a position \(M'\) with
\(\val(M')=\val(M)-1\ge0\); by induction \(o_R(M')\ne\outR\), hence \(o_L(M)=\outL\). If
\(\val(M)\le0\) then every Left move reaches \(\val(M')\le\val(M)-1<0\), so
\(o_R(M')=\outR\) by induction and \(o_L(M)=\outR\). Symmetrically
\(o_R(M)=\outR\iff\val(M)<0\). By the outcome table of Section~\ref{sec:outcomes},
\(o(M)=\outL,\outR,\outP\) according as \(\val(M)>0,<0,=0\); hence \(f\) is a mixed budget on
all heap sizes and the game is complete budgetary.
\end{proof}

\begin{remark}[The converse fails]\label{rem:canonical-converse}
Not every complete budgetary game is obtained from the canonical recurrence. For
\(\code{0.2:0.11}\), one has \(G(1)=-1\), \(G(2)=-\tfrac12\), and \(G(h)=h-3\) for \(h\ge3\).
Thus \(f=2G=(-2,-1,0,2,4,\dots)\) is an integer mixed budget on all heap sizes, so the game is
complete budgetary; nevertheless the recurrence of Definition~\ref{def:recurrence} fails at heap \(2\),
where \(L(2)=0>R(2)=-1\). The ten games in the
table row of \(\code{0.2:0.11}\) are all complete budgetary for the same reason.
\end{remark}

\subsection{Search algorithm and results}\label{sec:alg}

The search for complete budgets starts from the canonical recurrence. The recurrence of
Definition~\ref{def:recurrence} is a dynamic program over heap sizes. For a game with $d$ digits
the moves of a heap $h$ only reach heaps $<h$, so $f(1),f(2),\dots$ are computed in increasing
order; each $L(a),R(a)$ is a maximum/minimum over the finitely many moves. The algorithm
terminates at the first switch, which means that the canonical budget is absent; this does not
prove that the game is incomplete. For the two-digit sweep we use \(H=16\) (with larger cutoffs
for some checks); a final periodicity check locates a numerical tail in which no further switch
appears.

The finite two-digit sweep and the actual-value checks yield \(68\) complete budgetary candidates.
Of these, \(58\) (forming \(25\) rows of the table) are generated directly by the canonical
recurrence; the remaining \(10\) (the \(\code{0.2:0.11}\) row of
Remark~\ref{rem:canonical-converse}) are not obtained directly from the recurrence, but their
actual values give a mixed budget on all heap sizes. The scan is finite and does not by itself
prove exhaustiveness; the membership statements for the listed candidates are proved in the next
subsection.

Table~\ref{tab:complete-budgets} gives the closed-form budgets of these \(68\) games; games in
the same row share the same budget sequence. Throughout, $h\ge1$ and $k,m\in\N$; exceptional small
values are shown explicitly. The rows above the horizontal rule arise from the canonical
recurrence; the last row below the rule is the ten-game family of
Remark~\ref{rem:canonical-converse}.
{\small
\begin{longtable}{@{}>{\raggedright\arraybackslash}p{0.36\textwidth}>{\raggedright\arraybackslash}p{0.58\textwidth}@{}}
\caption{Closed-form budgets of the $68$ listed complete budgetary games (the rows above the horizontal rule form the canonical-recurrence family, and the row below it is the additional family).\label{tab:complete-budgets}}\\
\hline
\textbf{Games} & \textbf{Closed-form budget (proved for all $h$)}\\ 
\hline
\endfirsthead
\hline
\textbf{Games} & \textbf{Closed-form budget (proved for all $h$)}\\ 
\hline
\endhead
\code{0.02:0.01}, \code{0.4:0.01}, \code{0.42:0.01} & $f(2k)=k-2,\quad f(2k+1)=k$ \\
\code{0.04:0.01} & $f(3m)=m-1,\ f(3m+1)=m,\ f(3m+2)=m-1$ \\
\code{0.06:0.01}, \code{0.44:0.01}, \code{0.46:0.01} & $f(2)=-1,\quad f(h)=\lfloor(h-1)/2\rfloor\quad(h\ne2)$ \\
\code{0.1:0.01} & $f(1)=1,\ f(2)=-1,\ f(h)=0\quad(h\ge3)$ \\
\code{0.1:0.02}, \code{0.1:0.06} & $f(h)=\lfloor(3-h)/2\rfloor$ \\
\code{0.1:0.03}, \code{0.1:0.07} & $f(2k)=-k,\quad f(2k+1)=1-k$ \\
\code{0.1:0.04} & $f(h)=\lfloor(5-h)/4\rfloor$ \\
\code{0.1:0.05} & $f(4k+1)=1-2k,\ f(4k+2)=-1-2k,\ f(4k+3)=-2k,\ f(4k)=2-2k$ \\
\code{0.11:0.02}, \code{0.11:0.06} & $f(h)=\lfloor(4-h)/2\rfloor$ \\
\code{0.11:0.04} & $f(h)=\lfloor(7-h)/5\rfloor$ \\
\code{0.12:0.01} & $f(2k)=k-2,\quad f(2k+1)=k+1$ \\
\code{0.14:0.01} & $f(3m)=2m-2,\ f(3m+1)=2m+1,\ f(3m+2)=2m-1$ \\
\code{0.16:0.01} & $f(2)=-1,\quad f(h)=\lfloor(2h+1)/3\rfloor\quad(h\ne2)$ \\
\code{0.2:0.1}, \code{0.22:0.1}, \code{0.24:0.1}, \code{0.26:0.1}, \code{0.6:0.1}, \code{0.62:0.1}, \code{0.64:0.1}, \code{0.66:0.1}, \code{4.2:0.1}, \code{4.6:0.1} & $f(h)=h-2$ \\
\code{0.21:0.1}, \code{0.23:0.1}, \code{0.25:0.1}, \code{0.27:0.1}, \code{0.61:0.1}, \code{0.63:0.1}, \code{0.65:0.1}, \code{0.67:0.1} & $f(1)=-1,\quad f(h)=h-1\quad(h\ge2)$ \\
\code{0.4:0.1}, \code{0.44:0.1} & $f(h)=\lfloor(h-2)/3\rfloor$ \\
\code{0.4:0.11}, \code{0.44:0.11} & $f(h)=\lfloor(h-3)/4\rfloor$ \\
\code{0.41:0.1} & $f(3m)=2m-2,\ f(3m+1)=2m-1,\ f(3m+2)=2m+1$ \\
\code{0.42:0.1}, \code{0.46:0.1}, \code{4.0:0.1}, \code{4.4:0.1} & $f(h)=\lfloor(h-2)/2\rfloor$ \\
\code{0.42:0.11}, \code{0.46:0.11} & $f(h)=\lfloor(h-3)/2\rfloor$ \\
\code{0.43:0.1}, \code{0.47:0.1} & $f(1)=-1,\ f(3)=0,\ f(h)=\lfloor(2h-1)/3\rfloor\quad(h\ne1,3)$ \\
\code{0.45:0.1} & $f(3m+1)=2m-1,\ f(3m+2)=2m+1,\ f(3m)=2m-1\ (m\ge2),\ f(3)=0$ \\
\code{0.5:0.01}, \code{0.52:0.01} & $f(2k)=2k-3,\quad f(2k+1)=2k+1$ \\
\code{0.54:0.01}, \code{0.56:0.01} & $f(2)=-1,\quad f(h)=2\lfloor(h-1)/2\rfloor+1\quad(h\ne2)$ \\
\code{4.0:0.11}, \code{4.4:0.11} & $f(h)=\lfloor(h-3)/3\rfloor$ \\
\hline
\code{0.2:0.11}, \code{0.22:0.11}, \code{0.24:0.11}, \code{0.26:0.11}, \code{0.6:0.11}, \code{0.62:0.11}, \code{0.64:0.11}, \code{0.66:0.11}, \code{4.2:0.11}, \code{4.6:0.11} & $f(1)=-2,\ f(2)=-1,\ f(h)=2(h-3)\quad(h\ge3)$ \\
\hline
\end{longtable}
}

\subsection{Rigorous proof of the results}\label{sec:complete-proof}

The finite search above only produces candidates; it cannot guarantee that these candidates exhaust
all complete budgetary games. On the other hand, the budget formula of every candidate in the
table can be rigorously proved for all \(h\ge1\). The required finite checks are numerous and are
carried out with program assistance. Below we first prove the \(58\) games generated by the
canonical recurrence (the first \(25\) rows of the table), and finally treat the \(10\) additional
games in the last row.

For the \(58\) games generated by the canonical recurrence, the following criterion reduces the
proof of each candidate to finite checks. For a two-digit game and a candidate \(f\), one checks, for
every \(h\ge1\):
\begin{enumerate}
\item every Left move \(h\to(h_1,\dots,h_k)\) satisfies
  \(\sum_i f(h_i)\le f(h)-1\);
\item every Right move satisfies \(\sum_i f(h_i)\ge f(h)+1\);
\item if \(f(h)>0\), some Left move attains \(\sum_i f(h_i)=f(h)-1\);
\item if \(f(h)<0\), some Right move attains \(\sum_i f(h_i)=f(h)+1\).
\end{enumerate}
These are exactly the inequalities \(L(h)\le f(h)\le R(h)\) together with the simplest-integer
rule of Definition~\ref{def:recurrence}; by Lemma~\ref{lem:canonical} they imply that \(f\) is a
budget on all heap sizes. Every closed form of these \(58\) games is ultimately affine-periodic with period at most
\(5\) and a finite preperiod. Thus the required checks are finite: for one-heap moves the relevant
sum is affine in the quotient of \(h\); for a split \(h\to (a)+(h-k-a)\), after fixing
\(h\bmod p\) and \(a\bmod p\), the sum \(f(a)+f(h-k-a)\) is affine in \(a\), so its maximum and
minimum over the allowed interval occur at endpoints. What remains is finitely many linear
inequalities and finitely many residue-class witnesses for the sharp moves in (3) and (4).
These \(58\) games (the first \(25\) rows of the table) have all been proved by this finite
procedure. Their finite checks are performed by
\href{https://github.com/liang-kai-ruqi/automata_and_games/blob/main/budget_hierarchy/notes/verify_complete_budgets.py}{\texttt{verify\_complete\_budgets.py}},
which enumerates the finite prefix and uses Z3 to prove the tail inequalities for all \(h\). The
full proof record is
\href{https://github.com/liang-kai-ruqi/automata_and_games/blob/main/budget_hierarchy/notes/complete_budget_proofs.md}{\texttt{complete\_budget\_proofs.md}}.
The two examples below illustrate the checks.

\begin{example}[One-heap move]\label{ex:verify-simple}
For \(\code{0.2:0.1}\), Left reduces \(h\) to \(h-1\), while Right can only remove a heap of
size \(1\). The claimed budget is \(f(h)=h-2\). For \(h=1\), Right moves to the empty position, so
\(f(1)+1=0\); for \(h\ge2\), Left's unique option has value
\(f(h-1)=h-3=f(h)-1\), and Right has no move for \(h\ge2\). At \(h=2\) one has \(f(2)=0\);
for \(h\ge3\) one has \(f(h)>0\) and Left attains the equality. Thus the recurrence conditions
hold for every \(h\), and \(f(1)=-1<0<f(3)=1\), so the budget is mixed.
\end{example}

\begin{example}[Split move]\label{ex:verify-split}
For \(\code{4.0:0.1}\), Left splits \(h\) into \(a+(h-a)\), and Right can only remove a heap of
size \(1\). The claimed budget is \(f(h)=\lfloor(h-2)/2\rfloor\). For \(h\ge4\) and
\(1\le a\le h-1\),
\[
f(a)+f(h-a)
=\Big\lfloor\frac{a-2}{2}\Big\rfloor+\Big\lfloor\frac{h-a-2}{2}\Big\rfloor
\le\Big\lfloor\frac{h-4}{2}\Big\rfloor
=f(h)-1,
\]
with equality at \(a=2\). Thus every split option is at least one below the budget and the split
off a heap of size \(2\) attains the sharp bound. For \(h=1\) the only move is Right's removal of
the heap and \(f(1)+1=0\); for \(h=2,3\) one has \(f(h)=0\) and the same inequality holds
(without a sharp equality being needed). This proves the recurrence conditions for this row;
moreover \(f(1)=-1<0<f(4)=1\), so the budget is mixed.
\end{example}

Finally, the \(10\) additional games in the last row of the table are not generated by the
canonical recurrence. For them one has \(G(1)=-1\), \(G(2)=-\tfrac12\), and \(G(h)=h-3\) for
\(h\ge3\); thus \(f=2G\) is an integer mixed budget on all heap sizes. This is the only group not
obtained directly from the canonical recurrence. Their actual values, together with those of the
properly almost budgetary games, are proved for all \(h\) in
\href{https://github.com/liang-kai-ruqi/automata_and_games/blob/main/budget_hierarchy/notes/verify_support_membership.py}{\texttt{verify\_support\_membership.py}}.
The proof is summarized in
\href{https://github.com/liang-kai-ruqi/automata_and_games/blob/main/budget_hierarchy/notes/support_membership_proofs.md}{\texttt{support\_membership\_proofs.md}}.

\section{Almost budgetary games}\label{sec:almost}

Almost budgetary means that a cofinite set of heap sizes supports a mixed budget. Complete
budgetary games are the special case where the support is all of \(\N^+\).

\subsection{Search algorithm and results}\label{sec:almost-search}

The search is based on the definition of support. For each two-digit game, single-heap values are
computed in a finite range. By Theorem~\ref{thm:budget-support}, a cofinite mixed support
corresponds to a positive short game \(U\) and finitely many exceptions, such that every \(G(h)\)
on the support is an integer multiple of \(U\), with coefficients of both signs. The finite scan
records the non-numeric heap values, the signs of the integer values, and the corresponding
candidates \(D_U\), and filters the cofinite candidates; after excluding complete budgetary games
we obtain properly almost budgetary candidates. Since only finitely many \(h\) are checked, this
scan only produces candidates and cannot prove cofiniteness or the absence of omissions.

For the two-digit games the scan yields \(22\) properly almost budgetary candidates. Each one has
exactly one star-valued heap: size \(1\) in the first seven candidates, and size \(2\) in the
remaining fifteen. All other single-heap values are integers. The support is obtained by removing
that star heap; the removed heap cannot belong to any budget support, because its outcome is
\(\outN\), whereas the budget rule assigns only \(\outL\), \(\outR\), or \(\outP\) to a single
heap. Hence the supports below are cofinite and no game among them is complete budgetary.

The \(22\) candidates are:
\[
\begin{gathered}
\code{0.12:0.11},\ \code{0.16:0.11},\ \code{0.52:0.11},\ \code{0.56:0.11},\
\code{0.14:0.11},\ \code{0.5:0.11},\ \code{0.54:0.11},\\
\code{0.11:0.03},\ \code{0.11:0.07},\ \code{0.11:0.05},\
\code{0.21:0.11},\ \code{0.23:0.11},\ \code{0.25:0.11},\ \code{0.27:0.11},\\
\code{0.61:0.11},\ \code{0.63:0.11},\ \code{0.65:0.11},\ \code{0.67:0.11},\\
\code{0.41:0.11},\ \code{0.45:0.11},\ \code{0.43:0.11},\ \code{0.47:0.11}.
\end{gathered}
\]

Write \(q_p(h)=\lfloor(h-1)/p\rfloor\) and \(r_p(h)=(h-1)\bmod p\).
Table~\ref{tab:almost-values} lists the supports and actual values of these candidates; the budget
is \(f=G\) on the support. The support column also specifies the exceptional small value that is
retained. The formulas in the third column are
for \(h\ge3\); together with the displayed values at \(1,2\) they are proved for every heap
size in the next subsection.

{\small
\begin{longtable}{@{}>{\raggedright\arraybackslash}p{0.27\textwidth}>{\raggedright\arraybackslash}p{0.29\textwidth}>{\raggedright\arraybackslash}p{0.36\textwidth}@{}}
\caption{Supports and actual values of the \(22\) properly almost budgetary games. The star heap is omitted
from the support and the budget is \(f=G\) on the support. The table lists the \(22\) games
above.\label{tab:almost-values}}\\
\hline
\textbf{Games} & \textbf{Support} & \textbf{Actual values on the support}\\
\hline
\endfirsthead
\hline
\textbf{Games} & \textbf{Support} & \textbf{Actual values on the support}\\
\hline
\endhead
\code{0.12:0.11} & \(S=\N^+\setminus\{1\}\), \(G(1)=\st\), \(G(2)=-1\) & \(G(h)=q_2(h)-1\)\\
\code{0.16:0.11} & \(S=\N^+\setminus\{1\}\), \(G(1)=\st\), \(G(2)=-1\) & \(G(h)=\lfloor(h-2)/2\rfloor\)\\
\code{0.52:0.11} & \(S=\N^+\setminus\{1\}\), \(G(1)=\st\), \(G(2)=-1\) & \(G(h)=q_2(h)\) for \(h\) odd, \(q_2(h)-1\) for \(h\) even\\
\code{0.56:0.11} & \(S=\N^+\setminus\{1\}\), \(G(1)=\st\), \(G(2)=-1\) & \(G(h)=q_2(h)\)\\
\code{0.14:0.11} & \(S=\N^+\setminus\{1\}\), \(G(1)=\st\), \(G(2)=-1\) & \(G(h)=2q_6(h)+c_{r_6(h)}\), \(c=(-1,-1,0,1,0,0)\)\\
\code{0.5:0.11} & \(S=\N^+\setminus\{1\}\), \(G(1)=\st\), \(G(2)=-1\) & \(G(h)=2q_4(h)+c_{r_4(h)}\), \(c=(-1,-1,1,0)\)\\
\code{0.54:0.11} & \(S=\N^+\setminus\{1\}\), \(G(1)=\st\), \(G(2)=-1\) & \(G(h)=2q_4(h)+c_{r_4(h)}\), \(c=(-1,-1,1,1)\)\\
\code{0.11:0.03}, \code{0.11:0.07} & \(S=\N^+\setminus\{2\}\), \(G(2)=\st\), \(G(1)=1\) & \(G(h)=1-q_2(h)\)\\
\code{0.11:0.05} & \(S=\N^+\setminus\{2\}\), \(G(2)=\st\), \(G(1)=1\) & \(G(h)=-2q_8(h)+c_{r_8(h)}\), \(c=(1,1,0,0,0,-1,0,-1)\)\\
\code{0.21:0.11}, \code{0.23:0.11}, \code{0.25:0.11}, \code{0.27:0.11}, \code{0.61:0.11}, \code{0.63:0.11}, \code{0.65:0.11}, \code{0.67:0.11} & \(S=\N^+\setminus\{2\}\), \(G(2)=\st\), \(G(1)=-1\) & \(G(h)=h-3\)\\
\code{0.41:0.11} & \(S=\N^+\setminus\{2\}\), \(G(2)=\st\), \(G(1)=-1\) & \(G(h)=2q_6(h)+c_{r_6(h)}\), \(c=(-1,-1,0,0,1,0)\)\\
\code{0.45:0.11} & \(S=\N^+\setminus\{2\}\), \(G(2)=\st\), \(G(1)=-1\) & \(G(h)=2q_6(h)+c_{r_6(h)}\), \(c=(-1,-1,0,0,1,1)\)\\
\code{0.43:0.11}, \code{0.47:0.11} & \(S=\N^+\setminus\{2\}\), \(G(2)=\st\), \(G(1)=-1\) & \(G(h)=q_2(h)-1\)\\
\hline
\end{longtable}
}

\subsection{Rigorous proof of the results}\label{sec:almost-proof}

The finite search above only produces candidates; it cannot guarantee that these candidates exhaust
all properly almost budgetary games. On the other hand, the support and the actual values of every
candidate in the table can be rigorously proved for all \(h\). The finite base cases and the tail
checks require program assistance.

The formulas in Table~\ref{tab:almost-values} are not merely numerical observations. For each
of the \(22\) games the values at heaps \(1,2\) are checked directly; for every \(h\ge3\) the
game has no move for one side, so Lemma~\ref{lem:one-sided} applies. In fact, \(G(h)\) is the
least nonnegative integer \(x\) such that no Left option has value \(\ge x\) when Right has no
moves, and dually the largest nonpositive integer \(x\) such that no Right option has value
\(\le x\) when Left has no moves. The finitely many base cases and the Z3 proof record are
available at
\href{https://github.com/liang-kai-ruqi/automata_and_games/blob/main/budget_hierarchy/notes/verify_support_membership.py}{\texttt{verify\_support\_membership.py}}.
Thus \(f=G\) is an integer mixed budget on the cofinite support. Together with the star-value
argument this proves that the \(22\) games are properly almost budgetary.

\begin{example}[One-sided simplicity]\label{ex:almost-one-sided}
For \(\code{0.11:0.03}\), when \(h\ge3\) Left has no move and Right can only reduce \(h\) to
\(h-2\). From \(G(1)=1\), \(G(2)=\st\), and Lemma~\ref{lem:one-sided} one obtains \(G(h)=0\)
for \(h=3,4\); induction on \(h\) then gives \(G(h)=1-q_2(h)\) for every \(h\ge3\), in agreement
with the corresponding row of Table~\ref{tab:almost-values}.
\end{example}

From the actual values in the table we obtain the complete sum rule for these \(22\) games.
Let the star heap have size \(s\in\{1,2\}\), let \(M_\ast\) be the submultiset of star heaps,
and let
\[
B=\sum_{h\in M,\ h\ne s}G(h)
\]
be the sum of all other (integer-valued) heap values. Put \(p=|M_\ast|\bmod 2\). Then
\[
\begin{cases}
B>0 & \Longrightarrow \outL,\\
B<0 & \Longrightarrow \outR,\\
B=0,\ p=0 & \Longrightarrow \outP,\\
B=0,\ p=1 & \Longrightarrow \outN.
\end{cases}
\]
The scalar budget restricted to the cofinite support controls positions without star heaps.
A position containing star heaps has value \(B\) when \(p=0\) and \(B+\st\) when \(p=1\),
because an even number of stars cancels; \(B\) is an integer, so its sign determines the outcome
for \(B\ne0\), while for \(B=0\) only the parity of the number of star heaps remains. This gives
the complete sum rule for the \(22\) properly almost budgetary games.

\subsection{More digits: arbitrary star sets}\label{sec:more-digits}

In the two-digit classification above, each of the \(22\) properly almost budgetary games has
exactly one star heap, of size \(1\) or \(2\). This restriction is not general: in fact, every
finite nonempty set can occur as the set of star heaps.

\begin{proposition}[Arbitrary finite star sets]\label{prop:star-sets}
Let \(F\subset\N^+\) be finite and nonempty, and let \(p,q\in\N^+\setminus F\) be distinct. Let the
Left code have digit \(1\) at position \(i\) when \(i\in F\cup\{p\}\) and \(0\) otherwise, and let
the Right code have digit \(1\) at position \(i\) when \(i\in F\cup\{q\}\) and \(0\) otherwise.
Then the resulting game is properly almost budgetary, its set of star heaps is exactly \(F\), and
its support can be taken to be \(\N^+\setminus F\).
\end{proposition}

\begin{proof}
Every digit in these codes is \(0\) or \(1\), so both players can only remove an entire heap of
size \(i\), not part of it, and cannot split a heap. Hence
\[
G(h)=\begin{cases}
\st,&h\in F,\\
1,&h=p,\\
-1,&h=q,\\
0,&\text{otherwise}.
\end{cases}
\]
Let \(S=\N^+\setminus F\) and let \(f=G\) on \(S\). Then \(f(p)=1\), \(f(q)=-1\), and all other
values are \(0\); \(S\) is cofinite and \(f\) is mixed. For every position supported on \(S\), its
game value is the sum of the heap values, hence equals the integer \(\sum_{h\in M}f(h)\); its sign
determines the outcome. Thus \(f\) is a budget on \(S\), so the game is almost budgetary. Since
\(F\ne\varnothing\) and no star heap belongs to a budget support, the game is not complete
budgetary, and is therefore properly almost budgetary.
\end{proof}

The code length is \(\max(F\cup\{p,q\})\), so it can be arbitrarily large; the sizes and the
number of star heaps are unbounded.

\begin{example}[Three-digit codes with two star heaps]\label{ex:two-star-3digit}
The following three games have three-digit codes on both sides, and their star sets are the three
two-element subsets of \(\{1,2,3\}\):
\[
\begin{array}{c|c}
\text{game}&\text{set of star heaps}\\ \hline
\code{0.111:0.112}&\{1,2\}\\
\code{0.111:0.103}&\{1,3\}\\
\code{0.111:0.013}&\{2,3\}
\end{array}
\]
If \(F\) is the star set and \(r\) is the unique element of \(\{1,2,3\}\setminus F\), then
\[
G(r)=1,\qquad G(h)=\st\ (h\in F),\qquad
G(h)=-\Bigl\lfloor\frac{h-4}{3}\Bigr\rfloor\quad(h\ge4).
\]
Indeed, for \(h\ge4\) Left has no move, and Right can only reduce \(h\) to \(h-3\); the one-sided
simplicity lemma gives the tail formula by induction. Hence all single-heap values on
\(S=\N^+\setminus F\) are integers, with value \(1\) at \(r\) and a nonpositive tail that
eventually becomes negative, so \(f=G\) is a mixed budget on \(S\). All three games are properly
almost budgetary.
\end{example}

\section{Properly partial budgetary games}\label{sec:partial}

In this section we search for pair budgets among games that are neither complete budgetary nor
almost budgetary.

\subsection{Search algorithm and results}\label{sec:partial-list}

The search is carried out pair by pair. For each two-digit game that is neither complete
budgetary nor almost budgetary, and for each pair \((a,b)\) with \(b<a\le13\), we compute the
outcomes on the small grid
\[
\{\,m\cdot(a)+n\cdot(b):0\le m,n\le4\,\}
\]
and check whether there are integers \(f(a),f(b)\) of opposite signs such that every grid entry
equals \(\operatorname{sign}(m f(a)+n f(b))\). A pair passing this finite test is recorded as a
candidate. Since only the finite information \(m,n\le4\) is used, the search proves neither the
statement for all \(m,n\) nor the exhaustiveness of the candidate pairs or games; the statement
for all \(m,n\) is proved in the next subsection.

In the range \(b<a\le13\) we found \(225\) triples \((a,b)\) across \(167\) games (numerical check
with \(m,n\le4\)).

The full list is in
\href{https://github.com/liang-kai-ruqi/automata_and_games/blob/main/budget_hierarchy/results/octal/normal_partial_pair_witnesses.txt}{\texttt{normal\_partial\_pair\_witnesses.txt}}.
Typical pairs are \(\code{0.12:0.03}\) on \(\{2,1\}\) with \((f(2),f(1))=(-1,1)\),
\(\code{0.06:0.05}\) on \(\{3,2\}\) with \((1,-1)\), \(\code{0.05:0.02}\) on \(\{4,3\}\) with
\((1,-2)\), and at larger heaps \(\code{0.32:0.13}\) on \(\{7,2\}\) with \((2,-1)\). These counts
and lists come from a finite search.

\begin{figure}[t]
\centering
\href{https://github.com/liang-kai-ruqi/automata_and_games/blob/main/budget_hierarchy/figures/budget_classes_figure_normal.png}{\includegraphics[width=0.72\textwidth]{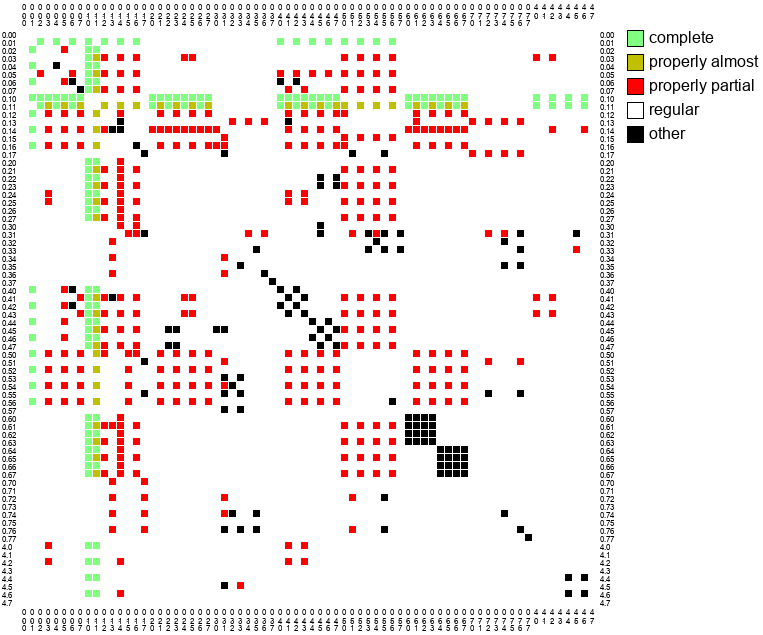}}
\caption{Normal-play classification including unsolved positions. Colors: complete (light
green), properly almost (olive), properly partial (red), regular (white), and unsolved
(black). The symmetric diagram enumerates the distinct two-digit codes. The support-budget
relations of the listed candidates have corresponding rigorous proofs; the DFA records are finite
verifications; the exhaustive classification and the strict class assignments are numerical. In this figure, \emph{regular} means the following. For an impartial game it means that the
eventual period of its SG values has been found (from which an outcome automaton can be
constructed); for a partisan game it means that an outcome DFA has been found. The \(72\)
trivial entries are also regular.}

\label{fig:dist}
\end{figure}

Figure~\ref{fig:dist} shows the classification of the \(2556\) non-trivial two-digit partizan
octal games together with the \(72\) trivial entries. The colors encode the three support
levels and two complementary statuses: light green complete budgetary, olive properly almost budgetary, red
properly partial budgetary, white regular, and black unsolved. The counts in the \(72\times72\)
diagram (with the symmetric upper triangle removed) are \(68\) complete budgetary games,
\(22\) properly almost budgetary games, \(167\) properly partial budgetary games, \(2295\) regular, and \(76\)
unsolved; the \(2295\) regular
entries include the \(72\) trivial entries. The \(76\) unsolved entries consist of the
\(46\) unsolved nontrivial partisan games and the \(30\) impartial diagonal games whose
SG periodicity is not known. Thus among the \(2556\) non-trivial games \(2299\) lie outside
the support hierarchy.

\subsection{Rigorous proof of the results}\label{sec:zerogame}

The search above only tests the finite grid \(m,n\le4\), so it cannot guarantee that it exhausts
all properly partial budgetary games. On the other hand, the pair budget recorded for every
listed triple can be rigorously proved for all \(m,n\). The proof uses the computation of
single-heap values and the zero-game cancellation below; the single-heap values are computed by
\texttt{pycgt} (see the footnote in Section~\ref{sec:outcomes}), and the candidate data are
recorded in
\href{https://github.com/liang-kai-ruqi/automata_and_games/blob/main/budget_hierarchy/results/octal/normal_partial_pair_witnesses.txt}{\texttt{normal\_partial\_pair\_witnesses.txt}}.

The linear-threshold behavior of $m\cdot(a)+n\cdot(b)$ is proved by a \emph{zero-game cancellation} between
the two heap values. Recall the game values $G(a),G(b)$ of Section~\ref{sec:outcomes}.

\begin{lemma}[Cancellation criterion]\label{lem:cancel}
Suppose $G(a)$ and $G(b)$ satisfy $c_a G(a)+c_b G(b)=0$ for positive integers $c_a,c_b$, and
$G(a)>0$, $G(b)<0$. Then the outcome of $m\cdot(a)+n\cdot(b)$ is
$\operatorname{sign}(m\,c_b-n\,c_a)$, with the sign of the budget $f(a)=c_b$, $f(b)=-c_a$.
\end{lemma}

\begin{proof}
Writing $U=G(a)/c_b=-G(b)/c_a$ (a positive game, since $G(a)>0$), we have
$G(a)=c_b U$ and $G(b)=-c_a U$, hence
\[
m\cdot(a)+n\cdot(b) = m\,G(a)+n\,G(b)=(m c_b-n c_a)\,U .
\]
The outcome of $k\,U$ is $\outL$ for $k>0$, $\outR$ for $k<0$, and $\outP$ for $k=0$. So the
outcome is $\operatorname{sign}(m c_b-n c_a)$, which is exactly $\operatorname{sign}(m f(a)+n f(b))$
with $f(a)=c_b$, $f(b)=-c_a$.
\end{proof}

\begin{example}[$\code{0.14:0.12}$ on $\{6,5\}$]\label{ex:partial1}
For $\code{0.14:0.12}$ the heap values are $G(6)=\up=\{0\mid\st\}$ and $G(5)=\down=\{\st\mid0\}$,
and $\up+\down=0$. Hence $c_6=c_5=1$ and
\[
m\cdot(6)+n\cdot(5)=(m-n)\,\up,
\]
so the outcome is $\operatorname{sign}(m-n)$, i.e.\ a pair budget with $f(6)=1$, $f(5)=-1$. 
\end{example}

\begin{example}[$\code{0.72:0.31}$ on $\{6,2\}$]\label{ex:partial2}
For $\code{0.72:0.31}$ the heap values are $G(6)=2\up$ and
$G(2)=\down=-\up$, and $2\up+2\down=0$. Hence $c_6=1$, $c_2=2$ and
\[
m\cdot(6)+n\cdot(2)=(2m-n)\,\up,
\]
so the outcome is $\operatorname{sign}(2m-n)$: a pair budget with $f(6)=2$, $f(2)=-1$. Note the
ratio $2:1$, reflecting that one heap of size $6$ cancels \emph{two} heaps of size $2$.
\end{example}

These two examples illustrate the general method: (i) compute the game values $G(a),G(b)$ (finite
short games); (ii) find a zero-game linear relation $c_a G(a)+c_b G(b)=0$; (iii) check the signs;
(iv) deduce the linear functional by Lemma~\ref{lem:cancel}. All steps are finite, and the step
``for all $m,n$'' is the algebra of Lemma~\ref{lem:cancel}, not a case check.

\section{Budget supports: structure, computation, and infinite supports}\label{sec:budget-supports}

\subsection{Budget supports and the structure theorem}

Under the support definition, the two-element case \(S=\{a,b\}\) corresponds to the partial
budgetary level. We now study support sets as objects in their own right. A support is called a
\emph{mixed budget support} if its budget takes both signs. For a positive short game \(U>0\), set
\[
D_U=\{h\ge1:\ G(h)\in\mathbb Z U\},
\]
where $G(h)$ is the single-heap value of Section~\ref{sec:outcomes}.

\begin{theorem}[Structure of budget supports]\label{thm:budget-support}
\(S\) is a mixed budget support if and only if there are a short game \(U>0\) and integers
\(k_h\) (\(h\in S\)), taking both signs, such that
\[
G(h)=k_hU\qquad(h\in S).
\]
\end{theorem}

\begin{proof}
If \(G(h)=k_hU\), then for any \(M\) supported on \(S\),
\[
\sum_{h\in M}G(h)=\Bigl(\sum_{h\in M}k_h\Bigr)U;
\]
since \(U>0\), its outcome is determined by the sign of \(\sum_{h\in M}k_h\).

Conversely, let \(f\) be a mixed budget on \(S\). Choose \(p,q\in S\) with \(f(p)>0>f(q)\)
and put \(z=-G(q)>0\), \(D=-f(q)>0\). For \(h\in S\) with \(f(h)>0\), consider the position
consisting of \(D\) copies of the \(h\)-heap and \(f(h)\) copies of the \(q\)-heap. Its \(f\)-sum is
$D f(h)+f(h)f(q)=0$, so its outcome is $\outP$ (in normal play a short game has value $0$ if and
only if its outcome is $\outP$), hence
\[
D\,G(h)+f(h)G(q)=0,\qquad\text{i.e.}\qquad G(h)=\frac{f(h)}D\,z.
\]
If $f(h)<0$, use $-f(h)$ copies of the $p$-heap and $f(p)$ copies of the $h$-heap; the same
argument gives $-f(h)G(p)+f(p)G(h)=0$, and substituting $G(p)=\frac{f(p)}D z$ again yields
$G(h)=\frac{f(h)}D z$. If $f(h)=0$, the single $h$-heap has $f$-sum $0$, so $G(h)=0$. Thus
\[
G(h)=\frac{f(h)}D\,z\in\frac1D\mathbb Z z\qquad(h\in S).
\]
The group $\frac1D\mathbb Z z$ is infinite cyclic, and every subgroup of it is cyclic; taking its
positive generator $U$ gives $G(h)=k_hU$. Since the outcome of a single heap agrees with the sign
of $f(h)$, the integers $k_h$ take both signs.
\end{proof}

\begin{corollary}\label{cor:budget-support}
(i) Every mixed budget support is contained in some $D_U$; if the coefficients in $D_U$ take both
signs, then $D_U$ is itself a mixed budget support and is maximal among supports with unit $U$.
If $U=mV$ for an integer $m\ge2$, then $D_U\subseteq D_V$.

(ii) If $G(h)$ is incomparable with $0$ (so the single heap has outcome $\outN$), then $h$
belongs to no budget support.

(iii) If $G(h)=0$, one may take $f(h)=0$. Hence, if zero-weighted heaps are counted in the domain,
one must distinguish the \emph{effective support}
$\operatorname{Supp}(f)=\{h:f(h)\ne0\}$ from the whole domain $S$.
\end{corollary}

\begin{proof}
(i) The ``only if'' direction of Theorem~\ref{thm:budget-support} shows that every mixed budget
support is contained in some $D_U$. If the coefficients in $D_U$ take both signs, the ``if''
direction applies to $D_U$ itself, and no support contained in $D_U$ can be larger. If $U=mV$,
then $k_hU=(k_hm)V$, so $D_U\subseteq D_V$.
(ii) A budget value $f(h)>0$, $<0$, or $=0$ forces the single-heap position to have outcome
$\outL$, $\outR$, or $\outP$, respectively, contradicting that $G(h)$ is incomparable with $0$.
(iii) Adding zero-valued heaps does not change the sign of any position, so one may take
$f(h)=0$; the effective support is therefore different from the full domain.
\end{proof}

\subsection{Computational overview and finite supports}\label{sec:finite-supports}

The following computations are numerical checks at finite cutoffs \(H\); except where explicitly
stated, they are not conclusions for all \(h\).
We computed the single-heap values $G(h)$ for all $167$ properly partial budgetary games: mostly up to $H=20$, and
for games whose effective-support sequence had not entered a periodic tail by $H=20$, up to
$H=26,40,60,100$ (a few large-value games only up to $H=20$). In all $167$ games the denominators
of numeric heap values are only $1,2$ for $H\le20$; spot checks up to $H\le40$ remain so.

After normalizing the $225$ witness pairs, the generator is of one of four types: $U=1$
($165$ pairs), $U=1/2$ ($14$ pairs), $U=\uparrow$ ($42$ pairs), or $U=1+\st$ ($4$ pairs). The
$167$ games split, according to their effective supports, as follows (``infinite/finite'' is
decided by the periodic tail observed within the computed range):
\begin{center}
\begin{tabular}{lcccc}
generator type & games & finite support & infinite support & undecided\\
\hline
numeric ($U=1$ or $1/2$) & $125$ & $73$ & $50$ & $2$\\
$\uparrow$ type & $42$ & $5$ & $37$ & $0$
\end{tabular}
\end{center}

The two undecided games are $\code{0.14:0.05}$ and $\code{0.54:0.15}$: they still show new sparse
numeric heap values up to $H=100$, without a recognizable period. Among the $125$ numeric games,
$6$ also have a mixed $1+\st$ support ($5$ infinite, $1$ finite); for $4$ of them the $1+\st$ support
is an additional maximal support incomparable with the numeric one.

Write $D_{\rm num}=\{h:G(h)\text{ is a number}\}$ for the maximal numeric support (in the computed
range it equals $D_{1/2}$) and $D_{\uparrow}$ for the maximal support with unit $\uparrow$.
Examples of finite supports are
\[
D_{\rm num}(\code{0.27:0.16})=\{1,2\},\qquad
D_{\uparrow}(\code{0.76:0.51})=\{2,10\}.
\]
The game $\code{0.47:0.12}$ even has two incomparable finite maximal supports:
\[
D_{\rm num}=\{1,2,7,8,13\},\qquad D_{1+\st}=\{3,4,7,8\}.
\]
Finite effective supports can be larger than the original two heaps: for example
$D_{\rm num}(\code{0.45:0.12})$ has $10$ elements. The largest finite supports observed are of
size $10$ for numeric type and $3$ for $\uparrow$ type. The per-game data are recorded in
\href{https://github.com/liang-kai-ruqi/automata_and_games/blob/main/budget_hierarchy/results/octal/partial_budget_support_summary.txt}{\texttt{partial\_budget\_support\_summary.txt}}.

\subsection{Periodic infinite supports}\label{sec:periodic-supports}

In the above computation, $87$ of the $167$ games have at least one infinite mixed effective
budget support ($50$ numeric, $37$ $\uparrow$-type). For these periodic examples the complement is
also infinite, consistent with the fact that they are not almost budgetary games.

\begin{proposition}[An infinite support of period $4$]\label{prop:period4}
For $\code{0.12:0.03}$,
\[
G(1)=1,\quad G(2)=-1,\quad G(3)=1+\st,\quad G(4)=-1+\st,
\]
and $G(h+4)=G(h)$ for all $h\ge1$. Consequently
\[
D_1=\{h:h\equiv1,2\pmod4\},\qquad
D_{1+\st}=\{h:h\equiv3,0\pmod4\}
\]
are infinite mixed budget supports; they are incomparable and both have infinite complement.
\end{proposition}
\begin{proof}
For $\code{0.12:0.03}$ and $h\ge3$, both Left and Right have only the move $h\mapsto(h-2)$, so
\[
G(h)=\{G(h-2)\mid G(h-2)\}.
\]
A direct computation of the four base values gives
$\{1+\st\mid1+\st\}=1$ and $\{-1+\st\mid-1+\st\}=-1$; induction on $h$ then gives period $4$. Moreover
$G(h)=\pm1$ exactly when $h\equiv1,2\pmod4$, and $G(h)=\pm(1+\st)$ exactly when
$h\equiv3,0\pmod4$, which yields the stated sets. Both signs occur, so the conclusion follows from
Theorem~\ref{thm:budget-support}.
\end{proof}

Another $\uparrow$-type example is $\code{0.72:0.31}$. Numerically one observes
\[
G(2)=-\uparrow,\qquad G(4)=0,\qquad
G(2m)=(2m-4)\uparrow\quad(m\ge3).
\]
Thus $D_{\uparrow}$ contains all even heaps and its complement contains all odd heaps; both are
infinite. The strict inductive proof of this formula is left open.

\subsection{Zero heaps and undecided tail patterns}\label{sec:open-tails}

Zero-valued heaps may be assigned $f(h)=0$ and hence added to a budget support unconditionally.
For example, the effective numeric support of $\code{0.26:0.14}$ is only $\{1,3\}$, while zero
heaps occur infinitely often at
\[
2,15,23,31,39,47,55,\dots
\]
so, if zero heaps are counted in the domain, its full numeric domain is infinite. Therefore the
finite/infinite statistics above refer to the effective support.

Apart from Proposition~\ref{prop:period4}, the periodic/finite assertions above come only from
finite numerical computations up to $H$; no induction proof for all $h$ has been given for the
individual games. For example, $\code{0.14:0.05}$ and $\code{0.54:0.15}$ keep producing new sparse
numeric heap values up to $H=100$ with no visible period. Strict inductive proofs of the tail
patterns, and an explanation of the observed numerical dichotomy (finite for most numeric-type
games, infinite for most $\uparrow$-type games), are left as open problems. The main obstacle is
that translating all options by the same non-numeric game does not give the sum of the game with
that game (e.g.\ $\{\up\mid\up\}\ne\up+\st$), so option periodicity does not directly imply
periodicity of the heap values.

\section{The mis\`ere case}\label{sec:misere}

\subsection{Support-based mis\`ere levels}

Under mis\`ere play the terminal position is a win for the player to move, so the sign convention
is
\[
\val(M)>0\Rightarrow\outL,\qquad
\val(M)<0\Rightarrow\outR,\qquad
\val(M)=0\Rightarrow\outN .
\]
A \emph{mis\`ere budget on a support \(S\)} is an integer map \(f:S\to\Z\) with this sign property
for every position supported on \(S\); it is mixed if it takes both signs. Complete budgetary, almost budgetary, and
partial budgetary levels are defined by full, cofinite, and two-element supports exactly as in
Definition~\ref{def:levels}, and we again count properly almost budgetary and properly partial budgetary games. A
support containing a \(\outP\)-position cannot carry a budget, since the three predicted outcomes
are only \(\outL,\outR,\outN\).

\subsection{The dual recurrence and the sign-flip theorem}

The dual recurrence remains a useful generator of candidate maps.

\begin{definition}[Dual recurrence]\label{def:dual}
Starting from \(f^{\circ}:\N^+\to\Z\), define the \emph{dual recurrence} by exchanging the roles of
Left and Right:
\[
L^{\circ}(a)=\max_{a\to(h_1,\dots,h_k)\text{ by Right}}\Bigl[1+\sum_i f^{\circ}(h_i)\Bigr],
\qquad
R^{\circ}(a)=\min_{a\to(h_1,\dots,h_k)\text{ by Left}}\Bigl[-1+\sum_i f^{\circ}(h_i)\Bigr],
\]
with \(f^{\circ}(a)\) the simplest integer in \([L^{\circ}(a),R^{\circ}(a)]\).
\end{definition}

\begin{theorem}[Sign flip]\label{thm:signflip}
For every heap \(a\), \(f^{\circ}(a)=-f(a)\), where \(f\) is the normal-play recurrence budget.
\end{theorem}

\begin{proof}
Induct on \(a\), assuming \(f^{\circ}=-f\) on all smaller heaps. Then
\[
L^{\circ}(a)=\max_{\text{Right}}\Bigl[1+\sum_i f^{\circ}(h_i)\Bigr]
=\max_{\text{Right}}\Bigl[1-\sum_i f(h_i)\Bigr]
=-\min_{\text{Right}}\Bigl[-1+\sum_i f(h_i)\Bigr]=-R(a),
\]
and symmetrically \(R^{\circ}(a)=-L(a)\). Hence \([L^{\circ},R^{\circ}]=[-R(a),-L(a)]\), and since
the simplest-integer rule commutes with negation, \(f^{\circ}(a)=-f(a)\).
\end{proof}

The dual recurrence and its sign flip generate candidate budgets, but they do not define the
mis\`ere classes: membership means that a mixed budget on a full/cofinite/pair support decides
the actual mis\`ere outcomes. The candidate maps must be checked against the outcome table.

\begin{lemma}[Tight normal budgets give mis\`ere budgets]\label{lem:tight-misere}
Let \(f\) be a complete normal budget. If every nonempty Left move \(h\to(h_1,\dots,h_k)\)
satisfies \(\sum_i f(h_i)=f(h)-1\), and every nonempty Right move satisfies
\(\sum_i f(h_i)=f(h)+1\), call \(f\) tight. Then \(f^\circ=-f\) determines the mis\`ere
outcome of every position:
\[
f^\circ(M)>0\Rightarrow\outL,\qquad
f^\circ(M)<0\Rightarrow\outR,\qquad
f^\circ(M)=0\Rightarrow\outN.
\]
\end{lemma}

\begin{proof}
Because \(f\) is a complete normal budget, a single heap \(h\) has outcome \(\outL\) when
\(f(h)>0\), so Left has a nonempty move; when \(f(h)<0\) it has outcome \(\outR\), so Right
has a nonempty move. Thus if \(f^\circ(h)>0\), then \(f(h)<0\) and that heap has a Right move;
if \(f^\circ(h)<0\), it has a Left move. Tightness is equivalent to every Left move increasing
\(f^\circ\) by \(1\) and every Right move decreasing it by \(1\).

We induce on the total size of a position \(M\), and set \(v=f^\circ(M)\). If \(v>0\), some
heap of \(M\) satisfies \(f^\circ(h)>0\), so \(M\) has a Right move. If Left has a move, it
leads to value \(v+1>0\), an \(\outL\) position by induction; if Left has no move, Left wins
immediately under mis\`ere play. Every Right move leads to value \(v-1\ge0\): it is an
\(\outL\) position when this value is positive and an \(\outN\) position when it is zero. Thus
Right loses regardless of who starts, so the outcome is \(\outL\). The case \(v<0\) is
symmetric. If \(v=0\), every Left move leads to value \(1\), an \(\outL\) position, and if
there is no Left move then Left wins immediately; the same argument applies to Right. Hence
both players win when starting, and the outcome is \(\outN\). The empty position has
\(v=0\) and outcome \(\outN\), completing the induction.
\end{proof}

\subsection{Finite support checks}

A finite computation at \(H=16\), using the dual-recurrence candidates and checking the
support-based sign rule, gives the following classification: \(7\) complete budgetary games,
\(0\) properly almost budgetary games, and \(135\) properly partial budgetary games. The
inclusive counts are \(7,7,142\). The \(72\) trivial entries are included in the figure as
``other''. The membership of the \(7\) complete budgetary games can be proved rigorously for all
\(h\); the \(135\) properly partial budgetary games currently have only finite-range evidence.
Below we list the budgets of the \(7\) complete budgetary games and then give the all-\(h\) proof.

{\small
\begin{longtable}{@{}>{\raggedright\arraybackslash}p{0.34\textwidth}>{\raggedright\arraybackslash}p{0.58\textwidth}@{}}
\caption{Mis\`ere budgets of the \(7\) complete budgetary games. Their all-\(h\) membership is proved by the tightness argument below.\label{tab:misere-complete-budgets}}\\
\hline
\textbf{Games} & \textbf{Mis\`ere budget \(f^\circ\)}\\
\hline
\endfirsthead
\hline
\textbf{Games} & \textbf{Mis\`ere budget \(f^\circ\)}\\
\hline
\endhead
\code{0.02:0.01} & \(f^\circ(2k)=2-k,\quad f^\circ(2k+1)=-k\)\\
\code{0.1:0.01} & \(f^\circ(1)=-1,\ f^\circ(2)=1,\ f^\circ(h)=0\quad(h\ge3)\)\\
\code{0.1:0.02} & \(f^\circ(h)=\lfloor(h-2)/2\rfloor\)\\
\code{0.1:0.03} & \(f^\circ(2k)=k,\quad f^\circ(2k+1)=k-1\)\\
\code{0.11:0.02} & \(f^\circ(h)=\lfloor(h-3)/2\rfloor\)\\
\code{0.12:0.01} & \(f^\circ(2k)=2-k,\quad f^\circ(2k+1)=-k-1\)\\
\code{0.2:0.1} & \(f^\circ(h)=2-h\)\\
\hline
\end{longtable}
}

The nonempty single-heap moves of these games are as follows (unlisted heap sizes have no
nonempty move):
\[
\begin{array}{@{}lll@{}}
0.02:0.01 & \text{Left: }h\to h-2\ (h\ge3) & \text{Right: }2\to\varnothing\\
0.1:0.01 & \text{Left: }1\to\varnothing & \text{Right: }2\to\varnothing\\
0.1:0.02 & \text{Left: }1\to\varnothing & \text{Right: }h\to h-2\ (h\ge3)\\
0.1:0.03 & \text{Left: }1\to\varnothing & \text{Right: }h\to h-2\ (h\ge3),\ 2\to\varnothing\\
0.11:0.02 & \text{Left: }1\to\varnothing,\ 2\to\varnothing & \text{Right: }h\to h-2\ (h\ge3)\\
0.12:0.01 & \text{Left: }h\to h-2\ (h\ge3),\ 1\to\varnothing & \text{Right: }2\to\varnothing\\
0.2:0.1 & \text{Left: }h\to h-1\ (h\ge2) & \text{Right: }1\to\varnothing
\end{array}
\]
Substituting the formulas in Table~\ref{tab:misere-complete-budgets} into this move list shows
that every nonempty Left move increases \(f^\circ\) by \(1\), and every nonempty Right move
decreases it by \(1\). By the sign-flip theorem, \(f^\circ=-f\), where \(f\) is the complete
normal budget proved in Section~\ref{sec:complete-proof}; hence \(f\) is tight. By
Lemma~\ref{lem:tight-misere}, \(f^\circ\) is a complete mis\`ere budget for these games, so the
membership of the \(7\) complete budgetary games holds for all \(h\).

The \(135\) properly partial budgetary games have pair budgets; these pair budgets currently
have only finite-range evidence. The finite search for the mis\`ere partial budgetary list
covers \(b<a\le6\). The lists are recorded in
\href{https://github.com/liang-kai-ruqi/automata_and_games/blob/main/budget_hierarchy/results/octal/support_complete_misere_codes.txt}{\texttt{support\_complete\_misere\_codes.txt}},
\href{https://github.com/liang-kai-ruqi/automata_and_games/blob/main/budget_hierarchy/results/octal/support_almost_misere_codes.txt}{\texttt{support\_almost\_misere\_codes.txt}}, and
\href{https://github.com/liang-kai-ruqi/automata_and_games/blob/main/budget_hierarchy/results/octal/support_partial_misere_codes.txt}{\texttt{support\_partial\_misere\_codes.txt}}.

\begin{figure}[H]
\centering
\href{https://github.com/liang-kai-ruqi/automata_and_games/blob/main/budget_hierarchy/figures/budget_classes_figure_misere.png}{\includegraphics[width=0.72\textwidth]{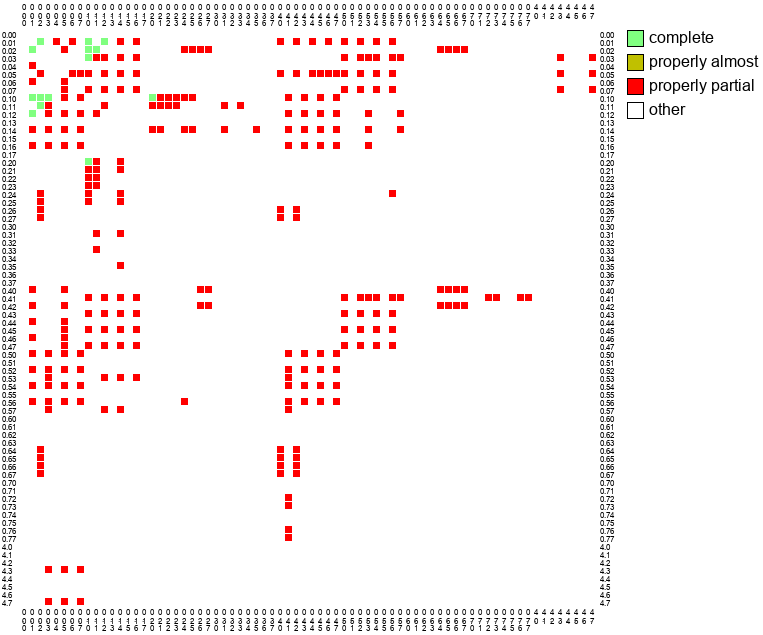}}
\caption{Numerically computed support hierarchy under mis\`ere play at \(H=16\). Colors: complete
(light green), properly almost (olive), properly partial (red), other (white). The diagonal diagram
contains the same \(72\) trivial entries as the normal-play figure. Membership of the complete
class is now proved for all \(h\); the properly partial class and the exhaustiveness of the
classification still rest on finite-range evidence. The figure no longer distinguishes whether
games in ``other'' have an outcome \(\DFA\) (because this would be too cluttered; see~\cite{LiangFA}).}
\label{fig:dist-misere}
\end{figure}

Only a few complete budgetary games and no mixed almost budgetary games remain. The
reason is structural: under mis\`ere play the terminal position is itself a switch, so most
heaps that are cold in normal play become hot, and it is harder to form a mixed budget support.
The dual-recurrence candidate is the sign flip of the normal-play recurrence, but the terminal
outcome convention changes the sign test from \(\outP\) to \(\outN\).

The \(135\) properly partial budgetary games still have no complete all-\(h\) proof. The main
difficulty is that mis\`ere play lacks the additive value theory of normal play: the terminal
outcome is \(\outN\) rather than \(\outP\), so the classical sign reversal and the support
structure theorem generate candidates but do not directly determine multiheap outcomes. A
two-element support need not even be closed under moves. For example, in \code{0.04:0.01} the
support \(\{2,4\}\) contains a Left move that splits \(4\) into two heaps of size \(1\), leaving
the support; hence a verification of the sign rule inside the support must also control the
resulting positions outside it. This exit issue is bypassed in normal play by the structure
theorem, while no analogous mis\`ere support theorem is available. Further progress would need
either a recursion for two-element supports that includes exit moves, or a suitable mis\`ere
quotient/value theory. Raising \(H\) alone cannot substitute for an all-\(h\) proof: the
classification changed between \(H=14\) and \(H=16\).
\section{Open problems}\label{sec:open}

We divide the open problems into two groups: the first concerns games outside the current support
hierarchy that have not been assigned to any known mechanism; the second concerns theoretical
questions inside the hierarchy.

\subsection{Open problems outside the current hierarchy}

\begin{problem}[Status of games outside the hierarchy]\label{prob:outside-status}
No game in the mixed-budget hierarchy has an outcome \(\DFA\). The games outside the current
support hierarchy that have been covered neither by the finite budget search for the three levels
nor by the \(\DFA\) search are listed below. The displayed budget
formulas or pair-budget relations for the \(68\) complete budgetary, \(22\) properly almost
budgetary, and \(167\) properly partial budgetary games have all been proved; what is not yet
determined is whether these three lists are exhaustive.

For the two-digit games the normal-play DFA computation of \cite{LiangFA}, applied with the
current support classification, leaves exactly \(46\) nontrivial partisan games outside both
the support hierarchy and the verified DFA list (up to interchanging Left and Right):
\[
\begin{gathered}
\code{0.14:0.13},\ \code{0.31:0.17},\ \code{0.35:0.33},\ \code{0.4:0.06},\ \code{0.41:0.13},\ \code{0.42:0.06},\\
\code{0.42:0.4},\ \code{0.43:0.41},\ \code{0.45:0.22},\ \code{0.45:0.23},\ \code{0.45:0.3},\ \code{0.45:0.31},\\
\code{0.46:0.44},\ \code{0.47:0.22},\ \code{0.47:0.23},\ \code{0.47:0.45},\ \code{0.51:0.17},\ \code{0.53:0.31},\\
\code{0.53:0.33},\ \code{0.54:0.32},\ \code{0.55:0.17},\ \code{0.55:0.31},\ \code{0.55:0.33},\ \code{0.57:0.31},\\
\code{0.57:0.33},\ \code{0.61:0.6},\ \code{0.62:0.6},\ \code{0.62:0.61},\ \code{0.63:0.6},\ \code{0.63:0.61},\\
\code{0.63:0.62},\ \code{0.65:0.64},\ \code{0.66:0.64},\ \code{0.66:0.65},\ \code{0.67:0.64},\ \code{0.67:0.65},\\
\code{0.67:0.66},\ \code{0.72:0.55},\ \code{0.74:0.32},\ \code{0.74:0.35},\ \code{0.76:0.31},\ \code{0.76:0.33},\\
\code{0.76:0.35},\ \code{0.76:0.55},\ \code{4.5:0.31},\ \code{4.6:4.4}.
\end{gathered}
\]
These \(46\) games are the off-diagonal black cells in Figure~\ref{fig:dist}; the diagonal
black cells there are the \(30\) impartial games with unknown SG periodicity.
Two structural features are visible: two triangular blocks, on
\(\{0.60,0.61,0.62,0.63\}\) and on \(\{0.64,0.65,0.66,0.67\}\), and two rectangular blocks,
\(\{0.45,0.47\}\times\{0.22,0.23\}\) and
\(\{0.53,0.55,0.57\}\times\{0.31,0.33\}\), while the remaining games are scattered. The
predicted single-heap outcome sequences of all \(46\) appear to be eventually periodic.

Apart from these \(46\), the remaining \(2253\) nontrivial games outside the hierarchy are either
impartial (the \(41\) with known SG periodicity and the \(30\) with unknown SG periodicity) or have
a verified outcome \(\DFA\) (\(2182\) games). By the Sprague--Grundy theorem~\cite{WW}, an impartial game
has \(\outN\) for a heap with nonzero SG value and \(\outP\) for a heap with SG value \(0\), so no
impartial game can have a budget support with both signs. By
Proposition~\ref{prop:partial-nodfa}, a game with an outcome \(\DFA\) cannot have a pair budget.
Therefore every possible omission from the three hierarchy lists must come from these \(46\)
games; the exhaustiveness of the lists is equivalent to determining whether any of these \(46\)
belongs to the current hierarchy support.

For each of these \(46\) games exactly one of the following three alternatives holds: (i) it
belongs to one of the current three budget levels, but the corresponding support or budget was
not found by the finite search; (ii) it has an outcome \(\DFA\), but the candidate \(\DFA\) was
not verified by the search; (iii) it belongs to neither the hierarchy nor the class of games
with outcome \(\DFA\), and has a more complex structure.

For one of them, \code{0.45:0.22}, the third alternative has been established; see
Example~\ref{ex:045022} and Proposition~\ref{prop:045022}. For the remaining \(45\) games,
determine which alternative holds.
The corresponding semilinear-automaton question is isolated as Problem~\ref{prob:spa}.
\end{problem}

\begin{problem}[Semilinear automata and games beyond the hierarchy]\label{prob:spa}
A semilinear (Parikh) automaton (SPA) is a finite automaton with integer weights on transitions
whose acceptance condition requires the total weight to belong to a finite union of linear sets
of the form \(b+\{\sum_{i=1}^k n_i c_i:n_i\ge0\}\). The one-counter rule in
Example~\ref{ex:045022} also passes the checks up to total size \(24\) for
\code{0.45:0.23}, \code{0.47:0.22}, and \code{0.47:0.23}; \code{0.57:0.33} has a shifted
rule under \(h\mapsto h+1\), which also passes the checks up to total size \(24\).

Which two-digit partizan octal games have SPA-recognizable outcome languages? Are all the
remaining \(45\) games in Problem~\ref{prob:outside-status} SPA-recognizable, and is there a
two-digit game that is neither regular nor SPA-recognizable? How does SPA-recognizability
relate to the support hierarchy and to the regular-language boundary? Finally, can
SPA-recognizability of the outcome language of a given two-digit game be decided, and can one
produce proofs (in particular for general multiple counters and arbitrary
semilinear acceptance sets, rather than finite-range tests)?
\end{problem}

\begin{example}[\code{0.45:0.22}: a one-counter SPA]\label{ex:045022}
For \code{0.45:0.22}, let \(n_h\) be the number of heaps of size \(h\). Set
\(p=n_2\bmod2\), \(q=n_3\), and
\[
W(M)=\sum_{h\ge4}\left\lfloor\frac{h-4}{2}\right\rfloor n_h-q-p.
\]
Then the outcome is given by the following rule: if there is no heap of size at least \(4\)
and \(p=q=0\), the outcome is \(\outP\); otherwise \(W\ge0\), \(W=-1\), and \(W\le-2\)
correspond to \(\outL,\outN,\outR\), respectively. The all-\(h\) statement for this
one-counter semilinear automaton follows by induction on the total number of tokens; the proof
and finite verification records are in \texttt{notes/spa\_045022.md}.
\end{example}

\begin{proposition}\label{prop:045022}
The game \code{0.45:0.22} of Example~\ref{ex:045022} has no outcome \(\DFA\) and is not partial
budgetary.
\end{proposition}

\begin{proof}
If the outcome language were regular, restrict to positions with \(n\) heaps of size \(6\) and
\(m\) heaps of size \(3\) (\(n,m\ge1\)). By the rule in Example~\ref{ex:045022}, \(W=n-m\), so
the outcome is \(\outL\) if and only if \(n\ge m\). Taking the inverse image under
\(a\mapsto\) a \(6\)-heap and \(b\mapsto\) a \(3\)-heap would give the regular language
\(\{a^n b^m:n\ge m\}\), a contradiction. Hence the game has no outcome \(\DFA\).

By the rule in Example~\ref{ex:045022}, the outcomes of a single heap for \(h=1,2,3\) and
\(h\ge4\) are \(\outP,\outN,\outN,\outL\), respectively; in particular, no single heap has
outcome \(\outR\). If the game had a pair budget, its mixed budget would have a positive and a
negative value on the support; the corresponding two single heaps would have outcomes
\(\outL\) and \(\outR\), contradicting the absence of a single-heap \(\outR\) outcome. Thus the
game has no pair budget and does not belong to the partial budgetary level.
\end{proof}

\subsection{Theoretical problems inside the hierarchy}

\begin{problem}[Properly partial budgetary games beyond the current range]\label{prob:partial-range}
Characterize the two-digit properly partial budgetary games for arbitrary pairs \((a,b)\) and arbitrary
positive generators \(U\). For which pairs does a game outside the complete budgetary and almost budgetary levels
admit a pair budget, can this be decided from the rules alone, and are there games whose only
witness is \(1+\st\) or another positive game not covered by the current list?
\end{problem}

\begin{problem}[Periodic structure on a fixed pair]\label{prob:partial-periods}
Determine whether a genuinely more complex periodic structure (beyond linear thresholds and
parity) occurs for the outcome of \(m\cdot(a)+n\cdot(b)\) on larger heap sizes, and prove a
uniform bound on the denominators of the numeric heap values involved.
\end{problem}

\begin{problem}[Tail patterns of budget supports]\label{prob:support-tails}
Prove or disprove the tail patterns of budget supports for properly partial budgetary games. Apart from
Proposition~\ref{prop:period4}, the finite/infinite assertions rest on finite-\(H\) numerical
evidence; decide the undecided cases \(\code{0.14:0.05}\) and \(\code{0.54:0.15}\), and prove the
``no further members'' assertions for finite supports, as well as the observed dichotomy:
finite for most numeric-type games and infinite for most \(\uparrow\)-type games.
\end{problem}

\begin{problem}[Full mis\`ere support theory]\label{prob:misere}
The mis\`ere membership of the \(7\) complete budgetary games is proved in
Section~\ref{sec:misere}; the lists of \(0\) properly almost budgetary games and \(135\) properly
partial budgetary games still come from finite-range computations. Give all-\(h\) membership
proofs for these \(135\) properly partial budgetary games, decide whether the classification is
exhaustive, and extend the classification to arbitrary pairs and codes.
\end{problem}

\begin{problem}[Arbitrary code length]\label{prob:arbitrary-length}
Which partizan octal games of arbitrary code length are complete budgetary, almost budgetary, or properly partial budgetary in
the support sense? How do the size of a mixed support and the DFA/non-DFA boundary depend on the
code?
\end{problem}

\paragraph{Data and code availability.} All scripts, data files, figures, proof notes, and finite
verification records for this paper are available in the GitHub repository
\url{https://github.com/liang-kai-ruqi/automata_and_games}. The supplementary package is in the
\href{https://github.com/liang-kai-ruqi/automata_and_games/tree/main/budget_hierarchy}{package directory of this repository}.
The complete normal-play classification of all \(2628\) unordered two-digit pairs is in
\href{https://github.com/liang-kai-ruqi/automata_and_games/blob/main/budget_hierarchy/results/octal/normal_two_digit_classification.txt}{\texttt{normal\_two\_digit\_classification.txt}}.

\paragraph{AI usage statement.} An AI tool (DeepSeek) was used during the
preparation of this paper to assist with drafting and proofreading parts of the
text, with writing the numerical--computation and verification programs, and
with literature search. The correctness of all mathematical proofs and numerical
results has been independently checked by the author, who is responsible for the
entire content.

\end{document}